\documentclass[11pt]{amsart}
\usepackage[T1]{fontenc}
\usepackage{lmodern,amsmath,amssymb,amsthm,mathtools,booktabs}
\usepackage[hmargin=1.05in,vmargin=1in]{geometry}
\usepackage[expansion=false]{microtype}
\usepackage[hidelinks]{hyperref}
\newtheorem{mainthm}{Theorem}

\newtheorem{theorem}{Theorem}[section]
\newtheorem{proposition}[theorem]{Proposition}
\newtheorem{lemma}[theorem]{Lemma}
\newtheorem{corollary}[theorem]{Corollary}
\theoremstyle{remark}
\newtheorem{remark}[theorem]{Remark}
\newcommand{\R}{\mathbb R}
\newcommand{\Z}{\mathbb Z}
\newcommand{\Q}{\mathbb Q}
\newcommand{\HH}{\mathbb H}
\newcommand{\HP}{\mathbb H\mathrm P}
\newcommand{\imH}{\operatorname{Im}\mathbb H}
\newcommand{\Sp}{\operatorname{Sp}}
\newcommand{\SO}{\operatorname{SO}}
\newcommand{\Diff}{\operatorname{Diff}}
\newcommand{\Id}{\mathrm{Id}}
\newcommand{\scal}{\operatorname{scal}}
\newcommand{\Ric}{\operatorname{Ric}}
\newcommand{\sign}{\operatorname{sign}}
\newcommand{\ind}{\operatorname{ind}}
\newcommand{\Vol}{\operatorname{Vol}}
\newcommand{\diam}{\operatorname{diam}}
\newcommand{\Met}{\mathcal R}
\newcommand{\Mod}{\mathcal M}
\newcommand{\cR}{\mathrm{R}}

\newcommand{\ip}[2]{\langle #1,#2\rangle}
\numberwithin{equation}{section}
\allowdisplaybreaks[2]

\title[Curvature moduli on homotopy spheres]{Infinitely many components of moduli spaces of positively curved metrics on homotopy spheres}
\author{Fuquan Fang}
\address{Department of Mathematics, Capital Normal University,
Beijing 100048, China}
\email{ffang@nankai.edu.cn}
\author{Kefeng Liu}
\address{Mathematical Sciences Research Center,\newline Chongqing University of
Technology, Chongqing 400054, China}
\email{kefengliu@cqut.edu.cn}
\author{Liangdi Zhang}
\address{Mathematical Sciences Research Center,\newline Chongqing University of
Technology, Chongqing 400054, China}
\email{ldzhang91@163.com}
\date{}
\makeatletter
\@ifundefined{subjclassname@2020}{%
  \@namedef{subjclassname@2020}{\textup{2020} Mathematics Subject Classification}}{}
\makeatother
\hypersetup{pdftitle={Infinitely many components of moduli spaces of positively curved metrics on homotopy spheres},pdfauthor={Fuquan Fang, Kefeng Liu, Liangdi Zhang}}
\begin{document}

\begin{abstract}
Every homotopy $7$-sphere, half of the $992$ oriented homotopy
$11$-spheres, and every one-sided quaternionic homotopy sphere in
dimension $4b+3$, $b\geq3$, admit strongly positively curved metrics
in infinitely many path-connected components of the positive scalar curvature moduli
space. Their conformal classes lie in infinitely many noncompact
components of the moduli space of conformal classes with nonnegative
Yamabe constant. On each of these seven- and eleven-dimensional spheres,
the $s$-invariant of Kreck and Stolz~\cite[Definition~2.12, p.~830]{KS}
has the same range on our metrics as on all positive scalar curvature metrics.
In dimension twenty-three the construction covers at least
$45\,263\,264$ oriented smooth types.
\end{abstract}

\maketitle

\section{Introduction}

On a fixed homotopy sphere, how many path components of the positive scalar
curvature moduli space contain a strongly positively curved metric?

Kreck and Stolz~\cite[Corollary~2.15]{KS} proved that the moduli space of
metrics of positive scalar curvature on a homotopy sphere of dimension
$4m-1$, $m\ge2$, has infinitely many components whenever it is nonempty.
For $m\ge2$, Wraith~\cite[Theorem~A]{WraithModuli} distinguished infinitely
many positive Ricci curvature components on homotopy $(4m-1)$-spheres
bounding parallelizable manifolds. Dessai~\cite[Main Theorem]{DessaiModuli}
did so for nonnegative sectional curvature on Milnor spheres.
We find strongly positively curved metrics in infinitely many positive
scalar curvature components on each of the spheres in Theorems~\ref{thm:seven-main}--\ref{overview:main}.

Gromoll and Meyer~\cite{GM}, Grove and Ziller~\cite{GroveZiller}, and
Goette, Kerin and Shankar~\cite{GKS} constructed nonnegatively curved
metrics on successively larger families of homotopy seven-spheres.
He, Liu and Yau~\cite[Theorem~1.1]{HLY7} obtained positive sectional
curvature on every homotopy seven-sphere. Deng, Hu and Zhang~\cite[Theorem~1.1]{DHZ}
and Chen, Deng and Zhang~\cite[Theorem~1.1]{CDHZ} obtained such metrics
on families in dimensions eleven and fifteen, respectively.
Galaz--Garc\'ia~\cite[Theorems~2.2 and~C]{GG} treats positive sectional
curvature on the one-sided family and computes its Eells--Kuiper invariant.
The strongly positive metrics come from Liu--Liu--Yau~\cite[Theorem~A]{LLY}.
We verify their residual symmetry in Subsection~\ref{part:metrics}.
The actions on our spin fillings and cobordisms force the APS indices
to vanish, so characteristic numbers distinguish components on each fixed sphere.

Write $\cR_g$ for the curvature operator on $\Lambda^2TM$, normalized to
be $\Id$ on the unit round sphere. A metric $g$ has \emph{strongly positive
curvature} if there is a smooth four-form $\omega$ such that
\[
 \cR_g+\omega>0,\qquad
 \ip{\omega(X\wedge Y)}{Z\wedge W}=\omega(X,Y,Z,W).
\]
The four-form modification of Thorpe~\cite{Thorpe}, used by
P\"uttmann~\cite{Puttmann} and by Bettiol and Mendes~\cite{BM},
preserves sectional curvature because $\omega(X,Y,X,Y)=0$. Thus

\begin{equation}\label{eq:curvature-inclusions}
 \Met_{\cR>0}\subseteq\Met_{\mathrm{strong}}
 \subseteq\Met_{\sec>0}\subseteq\Met_{\Ric>0}
 \subseteq\Met_{\scal>0}.
\end{equation}
Give each space of metrics its $C^\infty$ topology. Write
$\Mod_C(M)=\Met_C(M)/\Diff(M)$ for the moduli space and use a subscript
$1$ for volume one. Bettiol and Mendes~\cite[Theorems~2.3 and~2.7]{BM}
show that Riemannian submersions and Cheeger deformation preserve strong
positivity. By B\"ohm and Wilking~\cite[Theorem~1, p.~1079]{BohmWilking},
a closed connected manifold with positive curvature operator is
diffeomorphic to a spherical space form, which rules out exotic spheres.

To distinguish path components on a fixed homotopy sphere, we use the
$s$-invariant of Kreck and Stolz~\cite[Definition~2.12 and
Propositions~2.13--2.14, pp.~830--831]{KS}. It is defined for positive scalar curvature
metrics on closed spin $(4m-1)$-manifolds with vanishing real Pontryagin
classes. On an oriented homotopy sphere $M^{4m-1}$, $m\ge2$, the rational
number $s(M,g)$ is constant along paths of such metrics and changes sign
under orientation reversal. Metrics with different absolute $s$-values
therefore lie in different path components of $\Mod_{\scal>0}(M)$.

\begin{mainthm}\label{thm:seven-main}

Every homotopy $7$-sphere carries volume-one strongly positively curved
metrics in infinitely many path-connected components of $\Mod_{\scal>0}$.

\end{mainthm}

The examples are obtained from an orthogonal $\Sp(1)$-representation $V$
and an equivariant map $\beta:S(V)\to\Sp(1)$, where $\Sp(1)$ acts on itself
by conjugation. Put
\[
 \sigma_\beta(x)=\beta(x)^{-1}\cdot x,\qquad
 \Sigma_\beta=D(V)\cup_{\sigma_\beta}(-D(V)).
\]
The linear actions on the two disks give the \emph{residual action} on
$\Sigma_\beta$. In dimension seven we use simultaneous conjugation on
$\imH\oplus\HH$ and powers of the Blakers--Massey map. In dimensions
$4b+3$, $b\ge2$, we use the \emph{one-sided} representation
\[
 V_b=\R^3\oplus\HH^b,\qquad q\cdot(p,w)=(p,qw).
\]
Write $\mathbf{1}$ for the constant transition with value $1$. It gives the standard sphere.

For $d\ge5$, write $\Theta_d$ for the finite group of oriented homotopy
$d$-spheres under connected sum.

\begin{mainthm}\label{thm:eleven-main}
The one-sided family in dimension eleven consists of the $496$ oriented
types in $2\Theta_{11}\subset\Theta_{11}\cong\Z/992$.
Each carries volume-one strongly positively curved metrics in infinitely
many path-connected components of $\Mod_{\scal>0}$.
\end{mainthm}

\begin{mainthm}\label{overview:main}
Let $b\ge3$. Every sphere in the one-sided family in dimension $4b+3$,
including the standard sphere, carries volume-one strongly positively
curved metrics in infinitely many path-connected components of $\Mod_{\scal>0}$.
In dimensions $15$, $19$, $23$ and $27$ the family contains at least
\[
 1016,\qquad 32704,\qquad 45\,263\,264,\qquad 1\,048\,448
\]
oriented diffeomorphism types, respectively.
\end{mainthm}

By \eqref{eq:curvature-inclusions}, the same metrics distinguish components
of the strongly positive, positive sectional, and positive Ricci curvature
moduli spaces. In the one-sided family, taking successive powers of a
gluing map makes the oriented smooth type periodic. Along an arithmetic
progression of gluings representing the same sphere, the $s$-invariant
varies linearly with nonzero slope.

Index the oriented homotopy $7$-spheres and the $496$ oriented $11$-dimensional
types of Theorem~\ref{thm:eleven-main} by their Eells--Kuiper invariants
\[
 \mu(\Sigma_a)=a/28,\qquad
 \mu(\Lambda_c)=c/496\quad\text{in }\Q/\Z,
 \qquad 0\le a<28,\quad 0\le c<496.
\]
For a space of metrics $\mathcal U$ on an oriented sphere $M$,
let $s(\mathcal U)=\{s(M,g):g\in\mathcal U\}$.

\begin{corollary}\label{cor:full-s-values}
The sets of $s$-values, at arbitrary volume or at volume one, are
\[
 \begin{array}{c|cc}
 M & s(\Met_{\mathrm{strong}}(M)) & s(\Met_{\scal>0}(M))\\ \hline
 \Sigma_a & -a/28+\Z & -a/28+\Z\\
 \Lambda_c & -c/248+2\Z & -c/248+2\Z .
 \end{array}
\]
\end{corollary}

\begin{mainthm}\label{thm:geometry-main}
On each sphere $M$ in Theorems~\ref{thm:seven-main}--\ref{overview:main},
the constructed metrics lie in infinitely many noncompact path-connected components
of each of the spaces
$\Mod_{\mathrm{strong},1}(M)$, $\Mod_{\sec>0}(M)$,
$\Mod_{\Ric>0}(M)$ and $\Mod_{\scal>0}(M)$.
Their conformal classes lie in infinitely many noncompact connected components
of the moduli space of conformal classes with nonnegative Yamabe constant.
\end{mainthm}

Section~\ref{part:examples} describes the gluings, spin fillings, and
invariant metrics. The proofs of Theorems~\ref{thm:seven-main}--\ref{thm:geometry-main}
are in Subsections~\ref{sec:seven}, \ref{sec:eleven}, \ref{one:setup},
and~\ref{sec:conformal-moduli}, respectively.
Section~\ref{sec:period-arithmetic} proves the lower bound in dimension $23$
in Theorem~\ref{overview:main} and the period bounds used in
Theorem~\ref{thm:marked-spectrum}.

\section{Quaternionic gluings and invariant metrics}\label{part:examples}

\subsection{One transition function and two quotients}\label{sec:residual}

Write $G=\Sp(1)=\{u\in\HH:|u|=1\}$. Let $V$ be an oriented Euclidean space of dimension $d\ge5$
with an orthogonal $G$-action $q\cdot x$. Fix a smooth
equivariant map $\beta:S(V)\to G$, so that
\begin{equation}\label{eq:beta-equivariance}
 \beta(q\cdot x)=q\beta(x)q^{-1}.
\end{equation}
Here $D(V)$ is the unit disk and $S(V)=\partial D(V)$.
For the following two-chart description see Galaz--Garc\'ia~\cite[Definition~2.3 and Lemma~2.4, pp.~4--6]{GGpolar}, following the construction of two commuting actions by
Speran\c ca~\cite[Section~1.1, p.~3183, and Section~3.1, pp.~3186--3187]{Speranca}.
In the equivariant reentrance construction of Dur\'an--Rigas~\cite[Section~2]{DR}, the map used is $\alpha=\beta^{-1}$.

Glue two copies of $D(V)$ along the identity to obtain
$S^d=S(\R\oplus V)$. Denote the disks by $D_N,D_S$. Over them,
glue the products $D_N\times G$ and $D_S\times G$ by
\begin{equation}\label{eq:bundle-transition}
 (x,u)_N\sim(x,\beta(x)u)_S,\qquad x\in S(V).
\end{equation}
Denote the resulting $(d+3)$-manifold by $P_\beta$, or simply $P$.
Projection defines a principal $G$-bundle over $S^d$, with right action
$(x,u)h=(x,uh)$ for $h\in G$.

The commuting free left action is
\(q\star(x,u)=(q\cdot x,qu)\). In the quotient chart
\(y=u^{-1}\cdot x\), the boundary map is
\(\sigma_\beta(x)=\beta(x)^{-1}\cdot x\). Thus
\[
 P_\beta/G_{\rm right}=S^d,\qquad
 P_\beta/G_\star=\Sigma_\beta=D_N\cup_{\sigma_\beta}(-D_S).
\]
For the two quotient identifications see Galaz--Garc\'ia~\cite[Lemma~2.4]{GGpolar}.
For the oriented gluing and the orientation-preserving equivariant
diffeomorphism $\sigma_\beta$, see Galaz--Garc\'ia~\cite[Section~2.1, (2.1), and Lemma~2.1]{GG}. In particular \(\Sigma_\beta\) is an oriented
homotopy sphere.

The right and $\star$ actions commute. To use left actions
throughout the metric calculation, write right translation as
\[
 q\bullet(x,u)=(x,uq^{-1}).
\]
The $\star$ action is the auxiliary action. In its quotient
coordinate $y=u^{-1}\cdot x$, the commuting $\bullet$ action is
\begin{equation}\label{eq:residual}
 y=u^{-1}\cdot x\longmapsto
 (uq^{-1})^{-1}\cdot x=q\cdot y.
\end{equation}
This is the residual action on $\Sigma_\beta$. For $\beta=\mathbf{1}$,
both quotient spaces are standard spheres and the attaching map
is the identity. Subsection~\ref{part:metrics} uses these markings to identify the action on
the positively curved metrics.

\subsection{The conjugation and one-sided models}
\label{sec:concrete-models}

In dimension seven take $V_{\mathrm{conj}}=\imH\oplus\HH$,
with $q\cdot(p,w)=(qpq^{-1},qwq^{-1})$. Dur\'an--Mendoza--Rigas~\cite[Theorem~I, p.~5027]{DMR} give the following smooth Blakers--Massey map on $S^6$:
\begin{equation}\label{eq:bm-map}
 \beta_{\mathrm{BM}}(p,w)=
 \begin{cases}
 \displaystyle\frac{w}{|w|}\exp(\pi p)\frac{\bar w}{|w|},&w\ne0,\\[4pt]
 -1,&w=0.
 \end{cases}
\end{equation}
It satisfies \eqref{eq:beta-equivariance}. The gluing for
$\beta_{\mathrm{BM}}^n$ is simultaneous conjugation of $(p,w)$
by $\beta_{\mathrm{BM}}(p,w)^{-n}$. Dur\'an--P\"uttmann--Rigas~\cite[Theorem~1, p.~270, and its proof in Section~4, p.~278]{DPR}
identify these gluings with the powers of a generator of $\Theta_7$.
Put $\sigma=\sigma_{\beta_{\mathrm{BM}}}$ and
$\Sigma_n=\Sigma_{\beta_{\mathrm{BM}}^n}$. Choose the orientation
of the generator so that
\begin{equation}\label{eq:seven-topology}
 \Sigma_n=D(V_{\mathrm{conj}})\cup_{\sigma^n}(-D(V_{\mathrm{conj}})),
 \qquad [\Sigma_n]=n\in\Z/28,\qquad
 \mu(\Sigma_n)=\frac n{28}\pmod\Z.
\end{equation}
For $n=1$, Lemma~\ref{lem:seven-filling} gives the equivariant Milnor filling
with this orientation. The effective residual group is $\SO(3)$.
Its fixed point set is a circle, the double of the fixed interval in
$D(V_{\mathrm{conj}})$. The normal slice representation there is two
copies of the adjoint representation. Collinear nonzero imaginary
components have circle stabilizers, and linearly independent
imaginary components have trivial stabilizers.

For the second construction, let $G$ act on
$V_b=\R^3\oplus\HH^b$ by $q\cdot(p,w)=(p,qw)$.
We call this the one-sided action. It fixes \(S^2\) on the equator
and \(S^3\) on the glued sphere.
\begin{remark}\label{rem:bm-two-actions}
This choice matters even at $b=1$. With $\R^3=\imH$, the same
Blakers--Massey map satisfies \eqref{eq:beta-equivariance},
but its reentrance is
\[
 \sigma_{\beta_{\mathrm{BM}}}(p,w)=(p,w\exp(-\pi p)).
\]
As observed by Galaz--Garc\'ia~\cite[Remark~6.4]{GG}, the formula extends across
\(D^7\) with smooth inverse, so the resulting sphere is standard.
The exotic seven-spheres in \eqref{eq:seven-topology} use
simultaneous conjugation instead.
\end{remark}

Let $P_{b-1}=S(\HH^b)\to\HP^{b-1}$ be the left Hopf bundle. A gauge
transformation covers the identity and has the form $F_c(w)=c(w)w$,
where $c(qw)=qc(w)q^{-1}$. With pointwise multiplication of
multipliers, $F_c\circ F_d=F_{dc}$. A based family in its gauge group
$\mathcal G_{b-1}$ can be represented on $D^3$ by multipliers $c_p$
equal to $1$ near $\partial D^3$. The corresponding transition is
\[
 \beta(p,\sqrt{1-|p|^2}\,w)=c_p(w)\quad (|p|<1),\qquad
 \beta|_{S(\R^3)}=1 .
\]
By Galaz--Garc\'ia~\cite[Lemmas~3.3 and~3.6]{GG}, every one-sided sphere has
such a normalized transition. Fix a unit vector $w_0$. The slice degree of $\beta$ is
\begin{equation}\label{overview:degree}
 k(\beta)=\deg\bigl(p\longmapsto c_p(w_0):(D^3,\partial D^3)
                   \longrightarrow(\Sp(1),1)\bigr).
\end{equation}
The degree is independent of $w_0$ by path connectivity.

\subsection{Equivariant connected sum}\label{sec:trace}

Let $H$ be a compact Lie group and $V$ a faithful
oriented orthogonal $H$-representation space of dimension $d=4m-1\ge7$.
For an orientation-preserving
$H$-equivariant diffeomorphism $f:S(V)\to S(V)$, set
\[
 M_f=D(V)_N\cup_f D(V)_S
\]
where the second disk has the opposite orientation. Both centers are fixed
points, with their given linear coordinate charts.

\begin{lemma}\label{lem:trace}
Remove a concentric invariant disk from the south chart of $M_f$ and
from the north chart of $M_g$. Gluing the new boundaries by the identity
in their $V$ coordinates gives $M_{g\circ f}$ equivariantly. The oriented
trace $W_{f,g}$ is spin, has an effective $H$-action, and satisfies
\[
 \partial W_{f,g}=M_{g\circ f}\sqcup(-M_f)\sqcup(-M_g),
 \qquad W_{f,g}\simeq S^d\vee S^d .
\]
\end{lemma}

\begin{proof}
From the north disk of $M_f$ to the south disk of $M_g$ the transitions
are $f$, the identity, and $g$, in that order. The identity identifies
oppositely oriented chart boundaries. The trace attaches a single
$1$-handle $[-1,1]\times D(V)$ to the two incoming cylinders. The group
acts on the disk and fixes the interval. It remains effective on the
untouched charts. The trace retracts up to homotopy onto the two
incoming spheres joined by an interval, so $H^2(W_{f,g};\Z/2)=0$.
\end{proof}

\subsection{Spin fillings}\label{fill:section}

For a one-sided transition $\beta$, shrink the parameter support of its
normalized family so that $c_p=1$ for $|p|\ge3/5$. Take $D^4$ to be the
oriented disk of radius $1/\sqrt2$ in $\R\oplus\R^3$. On $S^3=\partial D^4$ put
\[
 f_a(w)=
 \begin{cases}
 c_p(w)w,&s\ge0,\\
 w,&s\le0,
 \end{cases}
 \qquad a=(s,p).
\]
The formulas agree near the equator. On the open upper hemisphere,
projection onto $p$ preserves the boundary orientation. Hence $a\mapsto g_a$,
defined by $f_a(w_0)=g_aw_0$, has degree $k(\beta)$.
Galaz--Garc\'ia~\cite[Lemma~3.7]{GG} gives the equivariant, oriented boundary identification
\[
 \Sigma_\beta=(D^4\times S^{4b-1})\cup_f(S^3\times D^{4b}),
 \qquad (a,w)\sim (a,f_a(w)),
\]
and the filling of Galaz--Garc\'ia~\cite[Lemma~3.8, Definition~3.9 and Proposition~3.10(iv)]{GG} is
\[
 Z_\beta=(D^4\times D(\gamma))\cup_{\Psi_\beta}(D^4\times\HP^b),
 \qquad
 \Psi_\beta(a,v)=(a,\iota(\widetilde f_a(v))).
\]
Here $\gamma$ is the Hopf line over $\HP^{b-1}$, and
$\widetilde f_a(hw)=h f_a(w)$ extends the gauge transformation to $D(\gamma)$.
Glue along $S^3\times D(\gamma)$ and round the corners using invariant collars.
The two parameter disks form $S^4$, oriented by the disk in the first block.
Over $S^4\times\{[w_0]\}$ the line bundle has transition $h\mapsto hg_a$.
The constant unit section on the second disk reads $g_a^{-1}$ on the boundary
of the first, giving Euler number $-k(\beta)$ as in Galaz--Garc\'ia~\cite[proof of Lemma~3.12, p.~17]{GG}.
In left projective coordinates
the embedding is $\iota(hw)=[w:\bar h]$. Its complementary disk is
$\{[z:1]:|z|\le1\}$. For $b=2$ its product with the parameter disk
is the index-eight handle in the fiber surgery of Deng--Hu--Zhang~\cite[Section~3.2, before (3.3)]{DHZ}.

On the two blocks let $q\in\Sp(1)$ fix the parameter disk and act by
$hw\mapsto(qh)w$ and $[w:t]\mapsto[w:tq^{-1}]$, respectively.
The actions agree along the gluing since $\overline{qh}=\bar hq^{-1}$
and $\widetilde f_a((qh)w)=(qh)f_a(w)$. On the two boundary faces
they act by $w\mapsto qw$ and $[z:1]\mapsto[qz:1]$, giving the residual
action under the boundary identification. The zero section in the disk bundle
and $z=0$ in the complementary disk give the fixed components.
The component at $z=0$ meets the boundary in the residual fixed $S^3$. By Galaz--Garc\'ia~\cite[Proposition~3.10(ii)]{GG}, the filling is $3$-connected and hence spin.

\begin{proposition}\label{fill:extension}
The residual $\Sp(1)$-action extends to the spin filling $Z_\beta$.
The extended action is semifree, with fixed components $S^4\times\HP^{b-1}$
and $D^4\times\{[0:1]\}$. Their normal representations are left
multiplication on $\HH$ and $\HH^b$, respectively.
\end{proposition}

\subsection{Characteristic numbers and the Eells--Kuiper invariant}\label{sec:topological-invariants}

Let $M^{4m-1}$ be an oriented homotopy sphere, $m\ge2$,
and let $W$ be a compact spin filling of $M$, i.e., $\partial W=M$.
Set
\begin{equation}\label{fill:Nm}
 c_m=\frac1{2^{2m+1}(2^{2m-1}-1)},\qquad
 N_m=\widehat A_{4m}+c_mL_{4m},
\end{equation}
where $\widehat A_{4m}$ and $L_{4m}$ are the degree-$4m$ components
in the conventions of Milnor--Stasheff~\cite{MS} and Hirzebruch~\cite{Hirzebruch}.
The coefficient of $p_m$ in $N_m$ vanishes.

Note that the map
\[
 H^{4i}(W,M;\Q)\longrightarrow H^{4i}(W;\Q)
\]
is an isomorphism for $0<i<m$, by the relative cohomology exact sequence. Therefore, the Pontryagin class $p_i(W)$ lifts to
a unique class $\bar p_i\in H^{4i}(W,M;\Q)$, and the polynomial
$N_m$ has an evaluation on the relative fundamental class $[W,\partial W]$.

For fillings in dimensions $8$  and $12$, we have
\begin{align}
 c_2&=\frac1{224},&N_2&=\frac{p_1^2}{896},\label{eq:n2}\\
 c_3&=\frac1{3968},&N_3&=\frac{-3p_1^3+4p_1p_2}{95232}.
 \label{eq:n3}
\end{align}

Put $a_m=1$ if $m$ is even and $a_m=2$ if $m$ is odd.
In the dimensions considered here, we use the normalization of Eells and Kuiper~\cite[equations~(6)--(7), p.~97, and~(9), p.~99]{EK}:
\begin{equation}\label{eq:mu}
 \mu(M)=\frac{\langle N_m(\bar p),[W,M]\rangle-c_m\sign W}{a_m}
                         \pmod\Z.
\end{equation}

\subsubsection{The seven-dimensional filling}

For the sphere $\Sigma_1$ of \eqref{eq:seven-topology}, take the oriented
real four-plane bundle $\xi\to S^4$ with transition
$v\mapsto u^2vu^{-1}$, $u\in S^3$, $v\in\HH$. In the notation of
Dur\'an--P\"uttmann--Rigas~\cite[equation~(2), pp.~271--272]{DPR},
its sphere bundle is $M^7_{2,-1}=M^7_3$, where $2,-1$ are the two exponents
and their difference is $3$.

\begin{lemma}\label{lem:seven-filling}
The sphere $\Sigma_1$ is equivariantly diffeomorphic to $M^7_3$.
The residual $\SO(3)$-action extends to $D(\xi)$, and
$\mu(\Sigma_1)=1/28$ with the orientation of \eqref{eq:seven-topology}.
\end{lemma}

\begin{proof}
Simultaneous conjugation on $u$ and $v$ commutes with the transition
$v\mapsto u^2vu^{-1}$ and has kernel $\{\pm1\}$. The resulting
$\SO(3)$-action on $D(\xi)$ restricts to the residual action on
$\Sigma_1$ via the sphere of Gromoll and Meyer~\cite{GM}, using the
equivariant identifications of Dur\'an--P\"uttmann--Rigas~\cite[Sections~4--5, pp.~278--279]{DPR}.

Choose the oriented generator $x\in H^4(S^4;\Z)$ so that
$e(\xi)=x$ and $\langle x,[S^4]\rangle=1$. The bundle formula of Eells and Kuiper~\cite[Section~6, p.~101]{EK} gives
$p_1(\xi)=\pm6x$. If $U$ is the Thom class, its
image in absolute cohomology is $x$. Thus $\bar p_1=\pm6U$ and
\[
 \sign D(\xi)=1,\qquad
 \langle\bar p_1^2,[D(\xi),S(\xi)]\rangle=36,\qquad
 \mu(S(\xi))=\frac{36-4}{896}=\frac1{28}.
\]
Transport the boundary orientation to the two-disk model.
\end{proof}

As described by Wraith~\cite[Section~2, pp.~1988--1990]{WraithModuli}, for $n\ge1$ the plumbing $|-nE_8|$ of tangent disk bundles of $S^4$
is $3$-connected and parallelizable, with intersection form $-nE_8$ and
homotopy-sphere boundary.
Thus \eqref{eq:mu} gives $\mu(\partial|-nE_8|)=n/28$, and
\eqref{eq:seven-topology} identifies its oriented boundary with $\Sigma_n$.

\subsubsection{The characteristic numbers of $Z_\beta$}\label{coeff:section}

The normal bundle $\xi_\beta$ of $S^4\times\HP^{b-1}$ in $Z_\beta$
is obtained by clutching two copies of $D^4\times\gamma$ using
$\widetilde f_a$. Let $k=k(\beta)$ be the slice degree in \eqref{overview:degree},
and put $m=b+1$ and $x=c_2(\gamma)$.
For the positive generator $y$ on $S^4$, the conventions of
Galaz--Garc\'ia~\cite[Lemmas~3.11--3.12]{GG} give
\[
 e(\gamma)=x,\qquad e(\xi_\beta)=c_2(\xi_\beta)=x-ky,\qquad
 \langle x^{b-1},[\HP^{b-1}]\rangle=(-1)^{b-1},
 \qquad \langle y,[S^4]\rangle=1 .
\]

The characteristic-number calculation of Galaz--Garc\'ia~\cite[Lemma~3.17, Proposition~3.20 and proof of Theorem~3.4]{GG} gives
\begin{equation}\label{fill:characteristic}
 \sign Z_\beta=0,\qquad
 \langle N_m(\bar p),[Z_\beta,\partial Z_\beta]\rangle=kC_b,
\end{equation}
where Galaz--Garc\'ia~\cite[Proposition~3.23]{GG} gives
\begin{equation}\label{coeff:C}
 \begin{aligned}
 r_b&=\frac1{a_m}[t^{2m}]
 \left(
 \frac{t\sqrt{1+t^2/4}}{2\operatorname{arsinh}(t/2)}
 +c_m\frac{t}{(1+t^2)\operatorname{artanh}t}
 \right),&
 C_b&=a_mr_b.
 \end{aligned}
\end{equation}
Here $[t^{2m}]$ extracts a Taylor coefficient. Hence
\begin{equation}\label{coeff:boundary}
 \mu(\Sigma_\beta)=kr_b\pmod\Z .
\end{equation}
The valuation formula of Galaz--Garc\'ia~\cite[Corollary~5.5]{GG} gives
\begin{equation}\label{coeff:valuation}
 v_2(C_b)=-2m+1+v_2(m),\qquad C_b\ne0 .
\end{equation}

\subsubsection{The eleven-dimensional specialization}
\label{sec:eleven-characteristic}

For $b=2$, Galaz--Garc\'ia~\cite[Table~1]{GG} gives $r_2=\frac{1}{5952}$.
Since $a_3=2$, we have $C_2=\frac{1}{2976}$, and
\eqref{fill:characteristic} gives
\begin{equation}\label{eq:n3-value}
 \langle N_3(\bar p),[Z_\beta,\partial Z_\beta]\rangle
 =\frac{k}{2976}; \qquad
 \mu(\Sigma _\beta)=\frac{k}{5952}\pmod\Z,
\end{equation}
with the orientation fixed in Section~\ref{fill:section}.

The APS formula uses the rational characteristic number in \eqref{eq:n3-value}.

\subsection{Slice degrees and smooth types}\label{sec:gauge-types}

\begin{proposition}\label{prop:exact-degree}
In dimension eleven, evaluation identifies
$\pi_3\mathcal G_1$ with $12\Z\subset\pi_3\Sp(1)\cong\Z$.
\end{proposition}

Liu--Liu--Yau~\cite[proof of Proposition~9.2, p.~29]{LLY} obtain this identification from the evaluation sequence. A positive generator
thus has slice degree $12$, and its $j$th power has slice degree $12j$.
In higher dimensions the restriction fibration of
Galaz--Garc\'ia~\cite[Lemma~4.2]{GG} gives the exact sequence
\[
 \pi_3\mathcal G_j\xrightarrow{\mathrm{res}_*}\pi_3\mathcal G_{j-1}
                  \xrightarrow{\partial}\pi_{4j+2}(S^3).
\]
Let $e_j$ be the exponent of $\pi_{4j+2}(S^3)$.
By Galaz--Garc\'ia~\cite[Proposition~4.3]{GG}, a normalized transition exists with slice degree
\begin{equation}\label{comp:k0}
 k_0(b)=\prod_{j=1}^{b-1}e_j .
\end{equation}
By Galaz--Garc\'ia~\cite[Lemmas~2.1 and~3.3]{GG}, equivariance and composition of disk gluings give
\begin{equation}\label{eq:one-sided-products}
 \sigma_{\alpha\beta}=\sigma_\alpha\circ\sigma_\beta,\qquad
 k(\alpha\beta)=k(\alpha)+k(\beta),\qquad
 [\Sigma_{\alpha\beta}]=[\Sigma_\alpha]+[\Sigma_\beta].
\end{equation}

\begin{theorem}\label{thm:topological-input}
Use the boundary orientations fixed above and take $\mu$-values in $\Q/\Z$.
\begin{enumerate}
\item[(i)] The conjugation models give all classes in
$\Theta_7\cong\Z/28$, with $\mu(\Sigma_n)=n/28$.

\item[(ii)] In dimension eleven take $k(\beta_0)=12$ and put
$\Lambda_j=\Sigma_{\beta_0^j}$. Then $\mu(\Lambda_j)=j/496$.
These spheres give $2\Theta_{11}$, with period $496$.

\item[(iii)] For $b\ge3$, let $\alpha:S(V_b)\to\Sp(1)$ be a normalized
one-sided transition. Choose $\beta_0$ with $k(\beta_0)=k_0(b)$, put
$h=\operatorname{ord}_{\Theta_{4b+3}}[\Sigma_{\beta_0}]$, and set
$\alpha_j=\alpha\beta_0^{hj}$ for $j\in\Z$. Then
\begin{equation}\label{eq:fixed-degree-family}
 \Sigma_{\alpha_j}\cong_+\Sigma_\alpha,\qquad
 k(\alpha_j)=k(\alpha)+hj\,k_0(b),
\end{equation}
where $\cong_+$ denotes oriented diffeomorphism. For $\alpha=\mathbf{1}$ the fixed
sphere is the standard $S^{4b+3}$.

\item[(iv)] In dimensions $15$, $19$, $23$, and $27$ the one-sided
family contains at least $1016$, $32704$, $45\,263\,264$, and
$1\,048\,448$ oriented diffeomorphism types, respectively.
\end{enumerate}
\end{theorem}

Part (i) is \eqref{eq:seven-topology}. Liu--Liu--Yau~\cite[Proposition~9.2]{LLY} identify the image in (ii) as $2\Theta_{11}$. In our boundary
orientation, Proposition~\ref{prop:exact-degree} and \eqref{eq:n3-value}
give the stated $\mu$-values. Their period is the smooth period since
$\mu$ is injective on $\Theta_{11}$ by Eells and Kuiper~\cite[Section~8]{EK}.
The product identities \eqref{eq:one-sided-products} give (iii).
In (iv) the bounds for dimensions $15$, $19$, and $27$ are the orders
detected by $\mu$ and tabulated by Galaz--Garc\'ia~\cite[Table~3]{GG}. The order calculation in
Corollary~\ref{cor:order23} gives the bound in dimension $23$.

\subsection{Invariant strongly positively curved metrics}\label{part:metrics}

\begin{theorem}\label{thm:realization}
Each sphere \(\Sigma_\beta\) of Section~\ref{sec:residual} admits
a strongly positively curved metric invariant under its residual
\(\Sp(1)\)-action.
\end{theorem}

\begin{proof}
For the transition pair \((\beta,\mathbf{1})\), use the caps constructed for Theorem~A by
Liu--Liu--Yau~\cite[Sections~5.1--5.3]{LLY}. We check that
their construction preserves the action required by the fillings.

In this specialization the transition \(u_S=\beta(x)u_N\) commutes
with \(u\mapsto uh^{-1}\). The southern connection of
Liu--Liu--Yau~\cite[Section~5.2]{LLY} acts by left multiplication.
Writing its equation for a horizontal curve as
\(\dot u+A_i(\dot x)u=0\) in either chart, right translation gives
\[
 \frac{d}{dt}(uh^{-1})+A_i(\dot x)uh^{-1}
     =(\dot u+A_i(\dot x)u)h^{-1}.
\]
Right translations also preserve the round fiber metric and its
radial scale. On the north cap they preserve the doubly warped
metric of Liu--Liu--Yau~\cite[Proposition~3.2]{LLY}.

The right action commutes with the auxiliary action and induces
isometries $x\mapsto h\cdot x$ on both quotient caps by \eqref{eq:residual}.
For the quotient metrics $g_N,g_S$, Liu--Liu--Yau~\cite[Section~5.3]{LLY}
give modifying forms $\omega_i$ with $\cR_{g_i}+\omega_i\ge c_i\Id$, $c_i>0$.
Averaging each $\omega_i$ over the residual action with normalized Haar measure gives
\[
 \cR_{g_i}+\bar\omega_i
 =\int_{\Sp(1)}h^*(\cR_{g_i}+\omega_i)\,dh\ge c_i\Id .
\]
By Liu--Liu--Yau~\cite[Proposition~5.1]{LLY}, the quotient boundary metrics match
and the sum of outward second fundamental forms is positive.
The attaching map is equivariant, so the gluing theorem of
Liu--Liu--Yau~\cite[Corollary~4.2]{LLY} applies with the common lower
bound $\tfrac12\min(c_N,c_S)>0$.

\end{proof}

\section{Boundary invariants and infinitely many components}\label{part:index}

We compute the Kreck--Stolz invariant of the metrics in
Theorem~\ref{thm:realization}. The group action forces the APS index
of each prescribed spin filling to vanish. The remaining
characteristic number varies linearly with the attaching data.

\subsection{The boundary invariant}\label{sec:invariant}

Let \(M^{4m-1}\) be an oriented homotopy sphere with a positive
scalar curvature metric \(g\), and let \(W\) be a compact spin filling.
Choose a metric \(G\) on \(W\) equal to \(du^2+g\) near the boundary.
The formula of Lichnerowicz~\cite{Lichnerowicz} gives invertibility
of the boundary Dirac operator (see also Lawson and Michelsohn~\cite{LM}). Write
\[
 I_W(g)=\ind_{\mathrm{APS}}D^+_{(W,G)} .
\]
By Kreck and Stolz~\cite[Remark~2.2(i), p.~828]{KS}, this integer is
independent of \(G\) and remains constant as \(g\) varies through
metrics of positive scalar curvature.

In the notation of Section~\ref{sec:topological-invariants}, the
formula of Kreck and Stolz~\cite[(2.11) and Proposition~2.13(iii)]{KS} is
\begin{equation}\label{eq:ks}
 s(M,g)=I_W(g)-\langle N_m(\bar p),[W,M]\rangle+c_m\sign W.
\end{equation}
For a disjoint union of homotopy spheres, the left side is the sum
over the boundary components with their induced orientations.
When \(4m\equiv4\pmod 8\), the quaternionic structure on the spinors
preserves the APS boundary condition, so the complex index is even
(see Kreck and Stolz~\cite[remark after Proposition~2.16, p.~832]{KS}).
Thus \(I_W(g)\in a_m\Z\), and \eqref{eq:mu} gives
\begin{equation}\label{eq:congruence}
 \frac{s(M,g)}{a_m}\equiv-\mu(M)\pmod{\Z}.
\end{equation}

\begin{lemma}\label{lem:moduli-invariant}
The function \(|s|\) is locally constant on \(\Mod_{\scal>0}(M)\)
and on each of its curvature subspaces. It is invariant under
constant rescaling.
\end{lemma}

This follows from Kreck and Stolz~\cite[Propositions~2.13(ii) and~2.14]{KS},
using the unique
spin structure for each orientation and the positive scalar curvature
path \(c^u g\), \(0\le u\le1\), \(c>0\), for constant rescaling.

\subsection{An equivariant criterion for index vanishing}\label{sec:index}

For an isometric compact-group action, let \(K:\mathfrak h\to T_xW\)
send \(\xi\) to its fundamental vector and let \(K^*\) use a
bi-invariant metric on \(H\). The Cheeger deformation is
\begin{equation}\label{eq:cheeger}
 C_t=(\Id+tKK^*)^{-1},\qquad G_t(u,v)=G(C_tu,v)
 \quad (t\ge0).
\end{equation}
See Bettiol and Mendes~\cite[Section~2.2]{BM} for the deformation
and their Theorem~2.7 for preservation of strong positivity. On an invariant product collar with the action
fixing the normal coordinate, \eqref{eq:cheeger} gives
\(G_t=du^2+g_t\). If \(\sec_g\ge0\) and \(\scal_g>0\),
O'Neill's formula preserves nonnegative sectional curvature and
every positive plane stays positive after reparametrization by
\(C_t^{-1}\). Thus \(\scal_{g_t}>0\).

\begin{proposition}\label{prop:index}
Let a compact Lie group with nonabelian Lie algebra act effectively
on a compact connected even-dimensional manifold $W$, preserving
each boundary component. Every invariant boundary metric with
$\sec\ge0$ and $\scal>0$ extends to an invariant metric with
$\scal>0$ that is a product near the boundary. If $W$ is spin, the
APS index of the prescribed metric is zero.
\end{proposition}

\begin{proof}
Extend the boundary metric to an invariant metric that is a product
on a collar, and double across the collar. Use a Cheeger deformation
by the identity component with a bi-invariant group metric invariant
under conjugation by the full group. The deformed metrics are then
invariant under the full action. By Cavenaghi et al.~\cite[Theorem~1.2]{CSS}, the double
has positive scalar curvature at some time $T$. On the collar the
boundary metrics $g_t$ form the positive scalar curvature path described above.

To recover the prescribed metric $g_0$, attach a collar to $W$ along
the reversed path. For smooth $\chi:[0,1]\to[0,1]$ equal to $1$ near
$0$ and $0$ near $1$,
the metric $L^2\,ds^2+g_{T\chi(s)}$ has scalar curvature
\[
 \scal(g_{T\chi(s)})+O(L^{-2})
\]
uniformly in $s$, since each normal derivative brings a factor of $L^{-1}$.
The compact path of boundary metrics has a positive scalar curvature
lower bound, so the collar has positive scalar curvature for large $L$.
It ends in a product with $g_0$. Identifying the extended collar with
a collar in $W$ gives the required extension and, in the spin case,
index zero by the APS Lichnerowicz argument
(see Kreck and Stolz~\cite[Remark~2.2(ii)]{KS}).
\end{proof}

\begin{corollary}\label{cor:fixed-action}
On an oriented homotopy \((4m-1)\)-sphere with a fixed effective
action of a compact Lie group with nonabelian Lie algebra,
all invariant metrics with \(\sec\ge0\) and \(\scal>0\) have
the same \(s\)-invariant.
\end{corollary}

\begin{proof}
Give \(W=M\times[0,1]\) the product action and prescribe \(g_0,g_1\)
at its ends. Its signature and relative Pontryagin correction are
zero. By Proposition~\ref{prop:index} and \eqref{eq:ks},
\[
 s(M,g_1)-s(M,g_0)=I_W(g_0\sqcup g_1)=0.
\]
\end{proof}

\subsection{Additivity under equivariant connected sum}

Write \(s(M_f)\) for the value in
Corollary~\ref{cor:fixed-action} for the marked disk gluing \(M_f\).

\begin{proposition}\label{prop:additivity}
Use the setup of Lemma~\ref{lem:trace} and suppose that
\(\mathfrak h\) is nonabelian. If \(M_f,M_g,M_{g\circ f}\) carry
invariant metrics with \(\sec\ge0\) and \(\scal>0\), then
\begin{equation}\label{eq:additivity}
 s(M_{g\circ f})=s(M_f)+s(M_g).
\end{equation}
The three boundary metrics may be chosen independently.
\end{proposition}

\begin{proof}
Prescribe the three metrics on \(\partial W_{f,g}\). Its APS
index vanishes by Proposition~\ref{prop:index}. The homotopy
equivalence \(W_{f,g}\simeq S^{4m-1}\vee S^{4m-1}\) implies
\[
 H^{2m}(W_{f,g};\Q)=0,\qquad
 H^{4i}(W_{f,g},\partial W_{f,g};\Q)
 \cong H_{4m-4i}(W_{f,g};\Q)=0 \quad(0<i<m).
\]
Thus \(\sign W_{f,g}=0\) and \(N_m(\bar p)=0\), since \(N_m\)
contains no \(p_m\). Apply \eqref{eq:ks} with the boundary
orientations in Lemma~\ref{lem:trace}.
\end{proof}

If all \(M_{f^n}\), \(n\in\Z\), carry such invariant metrics,
\eqref{eq:additivity} makes \(n\mapsto s(M_{f^n})\) additive. Hence
\[
 s(M_{f^n})=n\,s(M_f)\qquad(n\in\Z).
\]

\subsection{The seven-dimensional components}\label{sec:seven}

\begin{proposition}\label{prop:seven-exact}
For the orientation in \eqref{eq:seven-topology} and any
residual \(\SO(3)\)-invariant metric \(g\) on \(\Sigma_n\) with
\(\sec_g\ge0\) and \(\scal_g>0\),
\begin{equation}\label{eq:seven-s}
 s(\Sigma_n,g)=-\frac n{28}.
\end{equation}
\end{proposition}

\begin{proof}
For $n=1$, Lemma~\ref{lem:seven-filling} gives the equivariant Milnor
filling $W=D(\xi)$, with signature $1$ and relative Pontryagin number $36$.
It retracts to $S^4$, so it is spin. Proposition~\ref{prop:index} gives
$I_W(g)=0$, and \eqref{eq:ks} and \eqref{eq:n2} give
\[
 s(\Sigma_1,g)=0-\frac{36}{896}+\frac1{224}=-\frac1{28}.
\]
Theorem~\ref{thm:realization} supplies invariant metrics on all
powers, so \eqref{eq:additivity} gives the formula for every \(n\).
\end{proof}

\begin{proof}[Proof of Theorem~\ref{thm:seven-main}]
By Theorem~\ref{thm:topological-input}(i), every oriented homotopy
seven-sphere is represented by some \(\Sigma_a\), \(0\le a<28\).
Take \(n=a+28\ell\), \(\ell\ge0\). Pull the metrics \(g_n\) of
Theorem~\ref{thm:realization} back by orientation-preserving
diffeomorphisms \(F_\ell:\Sigma_a\to\Sigma_{a+28\ell}\). Then
\[
 |s(\Sigma_a,F_\ell^*g_{a+28\ell})|=\frac a{28}+\ell .
\]
These values remain distinct after volume normalization.
Apply Lemma~\ref{lem:moduli-invariant}.
\end{proof}

\subsubsection{The indices on parallelizable fillings}

For \(n>0\), take the parallelizable plumbing \(P_n=|-nE_8|\)
of Section~\ref{sec:topological-invariants}, and set \(P_0=D^8\),
\(P_{-n}=-P_n\). With oriented identifications
\(\partial P_n\cong\Sigma_n\), we have \(\sign P_n=-8n\) and
\(p_1(TP_n)=0\). For the metrics of Proposition~\ref{prop:seven-exact},
\eqref{eq:ks} and \eqref{eq:seven-s} give
\begin{equation}\label{eq:plumbing-index}
 I_{P_n}(g_n)=s(\Sigma_n,g_n)+\frac n{28}=0.
\end{equation}

A bi-invariant metric on $\Sp(2)$ induces the nonnegatively curved
submersion metric of Gromoll and Meyer~\cite{GM}. The residual action
preserves this metric (see Dur\'an, P\"uttmann and Rigas~\cite{DPR}). At every point its seven-dimensional
horizontal space contains a noncommuting pair, since an abelian
subalgebra of $\mathfrak{sp}(2)$ has dimension at most two. The group
curvature and O'Neill's formula give a positive plane. Hence its
scalar curvature is positive and its $s$-value is $-1/28$.

\subsubsection{Components arising from the standard-product quotients}
\label{sec:products}

The principal bundle $P_{\beta_{\mathrm{BM}}^n}\to S^7$ of
\eqref{eq:bundle-transition} has class $n[\beta_{\mathrm{BM}}]\in\pi_6\Sp(1)\cong\Z/12$
by Dur\'an, P\"uttmann and Rigas~\cite[Corollary~2.2, p.~273, and Section~4, p.~278]{DPR}.
For \(12\mid n\) its total space is \(S^3\times S^7\).
For \(n_0\in\{0,12,24,36,48,60,72\}\), put \(n_j=n_0+84j\),
\(j\ge0\). Since \(84=\operatorname{lcm}(12,28)\), the bundle
remains trivial and \(\Sigma_{n_j}\cong_+\Sigma_{n_0}\).
Equation~\eqref{eq:seven-s} gives
\begin{align}
 s(\Sigma_{n_j},g_{n_j})&=-\frac{n_0}{28}-3j,\label{eq:product-s}\\
 |s(\Sigma_{n_{j+1}},g_{n_{j+1}})|-|s(\Sigma_{n_j},g_{n_j})|
 &=3.\label{eq:product-step}
\end{align}
These seven oriented types form \(4\Z/28\subset\Theta_7\).
After oriented transport to \(\Sigma_{n_0}\), the metrics lie in
distinct path-connected components of \(\Mod_{\scal>0}(\Sigma_{n_0})\).

\subsection{The one-sided boundary invariant}\label{sec:one-sided-index}

\begin{theorem}\label{fill:absolute-s}
Let $\beta$ be a normalized one-sided transition. For every residual
$\Sp(1)$-invariant metric $g$ with $\sec_g\ge0$ and $\scal_g>0$,
\begin{equation}\label{fill:absolute-formula}
 I_{Z_\beta}(g)=0,\qquad s(\Sigma_\beta,g)=-C_b\,k(\beta).
\end{equation}
\end{theorem}

\begin{proof}
Use the oriented equivariant boundary identification of
Subsection~\ref{fill:section}. The filling action has a free orbit by
Proposition~\ref{fill:extension}. Apply Proposition~\ref{prop:index}
and substitute \eqref{fill:characteristic} into \eqref{eq:ks}.
\end{proof}

\subsection{The eleven-dimensional components}\label{sec:eleven}

\begin{proof}[Proof of Theorem~\ref{thm:eleven-main}]
Theorem~\ref{thm:topological-input}(ii) identifies the smooth
types and their period. Let \(h_j\) be a metric on
\(\Lambda_j=\Sigma_{\beta_0^j}\) given by
Theorem~\ref{thm:realization}. Since \(k(\beta_0^j)=12j\),
\eqref{eq:n3-value} and Theorem~\ref{fill:absolute-s} give
\begin{equation}\label{eq:eleven-final}
 \mu(\Lambda_j)=\frac{j}{496}\pmod\Z,\qquad
 s(\Lambda_j,h_j)=-\frac{j}{248}.
\end{equation}
For \(0\le c<496\), choose \(j=c+496\ell\), \(\ell\ge0\).
Transport the metrics to \(\Lambda_c\) by orientation-preserving
diffeomorphisms and normalize the volume. The absolute
\(s\)-values \(c/248+2\ell\) separate the components by
Lemma~\ref{lem:moduli-invariant}.
\end{proof}

\begin{proof}[Proof of Corollary~\ref{cor:full-s-values}]
For every $j\in\Z$, Theorem~\ref{thm:topological-input}(i)--(ii)
allows oriented transport from $\Sigma_{a+28j}$ to $\Sigma_a$ and from
$\Lambda_{c+496j}$ to $\Lambda_c$. By \eqref{eq:seven-s} and
\eqref{eq:eleven-final}, the resulting strongly positively curved metrics
realize $-a/28-j$ and $-c/248-2j$, respectively. Equation~\eqref{eq:congruence}
with $a_2=1$ and $a_3=2$ gives the reverse inclusions for positive scalar
curvature metrics. Rescaling preserves $s$.
\end{proof}

\subsection{Components on a fixed one-sided sphere}\label{one:setup}\label{one:fixed}

In dimension eleven, Theorem~\ref{thm:topological-input}(ii) and the
product identities \eqref{eq:one-sided-products} give
\eqref{eq:fixed-degree-family} with $k_0(2)=12$ and $h=496$.

\begin{theorem}\label{comp:fixed}
For $b\ge2$, use the maps \(\alpha_j=\alpha\beta_0^{hj}\)
in \eqref{eq:fixed-degree-family}. The sphere
\(\Sigma_\alpha\) admits strongly positively curved metrics \(g_j\)
with
\begin{equation}\label{comp:progression}
 s(\Sigma_\alpha,g_j)=-C_b\bigl(k(\alpha)+hj k_0(b)\bigr).
\end{equation}
For all sufficiently large \(j\), these metrics lie in distinct path
components of \(\Mod_{\scal>0}(\Sigma_\alpha)\).
\end{theorem}

\begin{proof}
Choose an invariant strongly positive metric on \(\Sigma_{\alpha_j}\)
by Theorem~\ref{thm:realization}, and pull it back to \(\Sigma_\alpha\)
by the oriented diffeomorphism in \eqref{eq:fixed-degree-family}.
The slice degree in that formula and \eqref{fill:absolute-formula} give
\eqref{comp:progression}. Since $hk_0(b)>0$ and $C_b\ne0$ by \eqref{coeff:valuation},
the absolute \(s\)-values are strictly increasing for all sufficiently
large \(j\). Apply Lemma~\ref{lem:moduli-invariant}.
\end{proof}

\begin{proof}[Proof of Theorem~\ref{overview:main}]
Use normalized representatives and apply Theorem~\ref{comp:fixed}.
Rescale to volume one. The smooth-type counts are those of
Theorem~\ref{thm:topological-input}(iv).
\end{proof}

\begin{corollary}\label{comp:actions}
Every one-sided sphere in Theorems~\ref{thm:eleven-main}
and~\ref{overview:main} carries infinitely many smooth conjugacy
classes of semifree \(\Sp(1)\) actions preserving strongly
positive metrics. Their fixed set is \(S^3\) and their fixed
normal representation is \(\HH^b\).
\end{corollary}

\begin{proof}
On each disk the fixed set is \(D^3\). Normalization of the
attaching map gives the identity near the common fixed sphere,
so the fixed set of the gluing is \(D^3\cup_{S^2}D^3=S^3\).
The normal action is left multiplication on \(\HH^b\).
For a fixed one-sided sphere \(\Sigma_\alpha\), transport the actions
and metrics of Theorem~\ref{comp:fixed} to that sphere.
If two actions were smoothly conjugate,
the conjugating diffeomorphism would transport one metric to an
invariant metric for the other action. Corollary~\ref{cor:fixed-action}
and orientation invariance of \(|s|\) would give equal absolute
values for the two metrics. Equation~\eqref{comp:progression}
excludes this for all sufficiently large indices.
\end{proof}

\subsection{The spectrum on a fixed smooth sphere}\label{sec:marked-spectrum}

For an oriented homotopy sphere \(M^{4m-1}\), \(m\ge2\), with a positive
scalar curvature metric \(g_0\), the full set of values is
\begin{equation}\label{eq:psc-spectrum}
 s(\Met_{\scal>0}(M))=s(M,g_0)+a_m\Z .
\end{equation}
The cylinder formula \eqref{eq:ks} puts differences of $s$-values in
$a_m\Z$. Kreck and Stolz~\cite[Proposition~2.13(iv) and proof of Corollary~2.15]{KS}
realize both shifts $\pm a_m$ by connected sum with metrics on the standard sphere.

We now compute the values supplied by the one-sided construction.
Write
\[
 A_b=\pi_3\mathcal G_{b-1},\qquad
 L\colon A_b\longrightarrow\Theta_{4b+3},
 \quad L(\beta)=[\Sigma_\beta],\qquad
 T_b=L(\ker k).
\]
We write $A_b$ additively. Equation~\eqref{eq:one-sided-products}
makes $L$ a homomorphism.
Let \(d_b>0\) generate \(k(A_b)\), and choose \(\beta_*\in A_b\)
with \(k(\beta_*)=d_b\). Define
\[
 H_b=\operatorname{ord}_{L(A_b)/T_b}\bigl(L(\beta_*)+T_b\bigr).
\]
The order is independent of the choice of \(\beta_*\).

\begin{theorem}\label{thm:marked-spectrum}
Fix an oriented class \(L(\alpha)\) in the one-sided family, and
transport invariant strongly positively curved metrics on its
marked representatives to \(M=\Sigma_\alpha\) by oriented diffeomorphisms.
Their \(s\)-values form the coset
\begin{equation}\label{eq:marked-spectrum}
 -C_b k(\alpha)+C_b d_b H_b\Z .
\end{equation}
This is also the set of values obtained using invariant metrics with
\(\sec\ge0\) and \(\scal>0\) on the same marked representatives.
The positive steps in the first five dimensions of this family are
\[
 \begin{array}{c|r}
 \dim M & |C_b|d_b H_b \\ \hline
 11 & 2\\
 15 & 15\\
 19 & 8082\\
 23 & 65\,667\,803\quad\text{or}\quad197\,003\,409\\
 27 & 39\,899\,994
 \end{array}
\]
All the assertions hold at volume one.
\end{theorem}

\begin{proof}
Every element of degree \(jd_b\) has the form \(j\beta_*+u\)
with \(u\in\ker k\). Thus
\[
 jd_b\in k(\ker L)
 \quad\Longleftrightarrow\quad
 jL(\beta_*)\in T_b
 \quad\Longleftrightarrow\quad H_b\mid j.
\]
The lifts of \(L(\alpha)\) are the elements of \(\alpha+\ker L\).
Their degrees are therefore \(k(\alpha)+d_bH_b\Z\).
Theorem~\ref{thm:realization} realizes every degree in this coset by
an invariant strongly positively curved metric, and
\eqref{fill:absolute-formula} evaluates \(s\) for every invariant
metric with \(\sec\ge0\) and \(\scal>0\).

Let \(Q_b\) be the reduced denominator of \(d_b r_b\).
The Eells--Kuiper invariant kills \(T_b\) by \eqref{coeff:boundary},
so \(Q_b\mid H_b\). If \(e\) is the reduced positive numerator
of \(|d_b r_b|\), then the step in \eqref{eq:marked-spectrum} is
\begin{equation}\label{eq:marked-step}
 a_{b+1} e\,\frac{H_b}{Q_b}.
\end{equation}
For $b=2$, injectivity of $\mu$ gives $H_b=Q_b$ and
\eqref{eq:n3-value} gives $e=1$. For $b=3,4,6$,
Proposition~\ref{prop:orders-cyclic} gives
$Q_b\mid H_b\mid\operatorname{ord} L(\beta_*)=Q_b$.
By Theorem~\ref{thm:slice-divisibility} and the values tabulated by Galaz--Garc\'ia~\cite[Table~3]{GG}, the
respective numerators are $15$, $4041$, and $19949997$.
In dimensions $23$ and $27$, $k_0(b)r_b$ has even reduced denominator.
If $d_b=k_0(b)/2$, the denominator doubles and the numerator is unchanged.

In dimension $23$ we thus have $e=95033$. Both $\mu$ and the signature
invariant used in Corollary~\ref{cor:order23} vanish on $T_b$. Their
joint value on $L(\beta_*)$ has order $691Q_b$. That corollary gives
\[
 691Q_b\mid H_b\mid\operatorname{ord}L(\beta_*)\mid 3\cdot691Q_b .
\]
Substitution in \eqref{eq:marked-step} gives the two listed steps.
Rescaling preserves all these values.
\end{proof}

\begin{remark}\label{rem:marked-three}
In dimension twenty-three let
\(p\colon\Theta_{23}\to\operatorname{coker}J_{23}\) be the stable
normal invariant. The smaller step occurs exactly when
\[
 p\bigl(691 Q_b L(\beta_*)\bigr)\in p(T_b).
\]
Both \(\mu\) and the signature invariant \(\rho_{691}\) of
\eqref{eq:signature-invariant} vanish on \(691Q_b L(\beta_*)\)
and on \(T_b\). The proof of Corollary~\ref{cor:order23} exhibits an element
of the order-$691$ kernel of $\mu|_{bP_{24}}$ on which $\rho_{691}$ is
nonzero. Hence $(\mu,\rho_{691})$ is injective on $bP_{24}=\ker p$.
The displayed condition therefore implies
\(691Q_b L(\beta_*)\in T_b\), and the converse is immediate.
Since \(8\mid Q_b\), only the three-primary part of
\(\operatorname{coker}J_{23}\) enters the test.
\end{remark}

\subsection{Noncompactness of the distinguished components}
\label{sec:noncompact-components}

\begin{proposition}\label{prop:noncompact}
Let a compact Lie group \(H\) act on a closed connected
\(d\)-manifold \(M\), preserving a strongly positive metric \(g\).
Suppose it is nontransitive and its positive-dimensional orbits
have full measure. Then the path-connected component of
\(\Mod_{\mathrm{strong},1}(M)\) containing the class of
\(\Vol(M,g)^{-2/d}g\) contains a path with unbounded diameter.
\end{proposition}

\begin{proof}
Let \(g_t\) be the Cheeger deformation and \(v(t)=\Vol(M,g_t)\).
By \eqref{eq:cheeger},
\[
 v(t)=\int_M \det(\Id+tKK^*)^{-1/2}\,dV_g\ \longrightarrow\ 0 .
\]
The integrand is at most one and converges to zero at every
positive-dimensional orbit. The limit follows by dominated
convergence. The distance between two orbits in \((M,g_t)\)
equals their distance in \((M,g)\): their preimages in the
Cheeger submersion are the two old orbits times \(H\), and the
distance between those sets is unchanged in the product metric.
Write \(D>0\) for the diameter of the common quotient metric.
Then
\begin{equation}\label{eq:diameter}
 \diam\bigl(M,v(t)^{-2/d}g_t\bigr)
 \ge D\,v(t)^{-1/d}\longrightarrow\infty.
\end{equation}
Bettiol and Mendes~\cite[Theorem~2.7]{BM} show that the deformation
preserves strong positivity, so the normalized path stays in the volume-one
strongly positive space. Diameter is continuous and
diffeomorphism invariant. Any component containing the path,
in this or a larger curvature moduli space, is noncompact.
\end{proof}

\subsection{Components in conformal moduli}\label{sec:conformal-moduli}

On an oriented homotopy sphere \(M\), write \(D_g\) for the spin
Dirac operator. Let \(\Met_{\mathrm{inv}}(M)\) be the space of metrics
with \(\ker D_g=0\). Write \([g]\) for the conformal class of \(g\),
and \(Y([g])\) for its Yamabe constant. We give conformal moduli the
quotient topology from the smooth topology on metrics, identifying
metrics that differ by a diffeomorphism and a smooth positive
conformal factor.

\begin{proposition}\label{prop:conformal-branches}
On each homotopy sphere in Theorems~\ref{thm:seven-main},
\ref{thm:eleven-main}, and~\ref{overview:main}, the distinguished
metrics with different \(|s|\)-values lie in distinct connected
components of \(\Met_{\mathrm{inv}}(M)/\Diff(M)\). Their conformal
classes also lie in distinct connected components of both the
invertible-Dirac conformal moduli and its subspace \(Y\ge0\).
Each of these components is noncompact.

Every path in the full conformal moduli space joining two such classes
with different $|s|$-values meets a class with negative Yamabe constant
and nonzero Dirac kernel.
\end{proposition}

\begin{proof}
The boundary formula \eqref{eq:ks} defines \(s(M,g)\) whenever
\(D_g\) is invertible. For two spin fillings $W_0,W_1$ of $(M,g)$,
APS gluing and the index and signature theorems on $W_0\cup_M(-W_1)$
give the same value in \eqref{eq:ks} for both fillings.
The APS index is locally constant in this
open set, since the boundary spectral projection varies continuously
while zero stays outside the spectrum
(cf.\ Kreck and Stolz~\cite[Remark~2.2]{KS}).
The resulting invariant agrees with the intrinsic Kreck--Stolz
formula on the invertible locus by the APS theorem. In particular,
orientation-preserving diffeomorphisms preserve it, and reversing
orientation changes its sign. Here the spin structure is unique
for each orientation.

For \(\widetilde g=e^{2u}g\), the conformal Dirac formula is
\[
 D_{\widetilde g}\bigl(e^{-(d-1)u/2}\psi\bigr)
       =e^{-(d+1)u/2}D_g\psi,
 \qquad d=\dim M,
\]
under the canonical identification of the spinor bundles
(see Lawson and Michelsohn~\cite{LM} and Hitchin~\cite{Hitchin}). Thus the path \(e^{2\tau u}g\), \(0\le\tau\le1\),
stays in \(\Met_{\mathrm{inv}}(M)\). It follows that \(|s|\)
descends as a locally constant function to both moduli spaces.

If \(Y([g])\ge0\), the Yamabe theorem supplies a representative
\(h\in[g]\) of constant nonnegative scalar curvature
(see Lee and Parker~\cite{LeeParker}).
A nonzero harmonic spinor for \(h\) would satisfy
\[
 0=\int_M\left(|\nabla\psi|^2+\tfrac14\scal_h|\psi|^2\right)dV_h,
\]
so it would be parallel. A nontrivial de Rham product would then have
a parallel factor volume form of intermediate degree. In the irreducible
nonflat case, each possible holonomy group of a manifold with a parallel
spinor also preserves a form of intermediate degree
by the classification of Wang~\cite{WangParallel}.
Either case contradicts the cohomology of a homotopy sphere, since a
nonzero parallel form is harmonic. Compactness and simple connectivity
exclude the flat case. Thus $Y([g])\ge0$ implies $\ker D_g=0$.
A path joining classes with different $|s|$ must meet the complement
of the invertible locus, where $Y<0$.

For noncompactness, take the Cheeger deformation $g_t$ of a distinguished
metric under the residual action. The principal orbits are free and
three-dimensional for both groups. Fix a compact domain $U$ of positive
volume in the free locus. In the Cheeger submersion
\[
 (M\times H,g+t^{-1}Q)\longrightarrow(M,g_t),
\]
take \(Q\) bi-invariant with sectional curvature \(\kappa>0\).
On \(U\), the three eigenvalues \(\lambda_i\) of \(K^*K\) are
bounded away from zero. Choose \(Q\)-orthonormal eigenvectors
\(\xi_i\) and put \(E_i=K\xi_i/\sqrt{\lambda_i}\). The horizontal
lifts of the \(g_t\)-orthonormal orbit vectors
\(V_i=\sqrt{1+t\lambda_i}\,E_i\) are
\[
 \widetilde V_i=
 \frac{(E_i,-t\sqrt{\lambda_i}\,\xi_i)}{\sqrt{1+t\lambda_i}}.
\]
For vectors \(X_a\) orthonormal and perpendicular to the orbits,
the lifts are \((X_a,0)\).

To bound the O'Neill tensor over $U$, extend a unit vertical vector
$Z_\xi=(K\xi,\xi)$ by its fundamental field with fixed $\xi$.
Freeness on $U$ bounds $\|\xi\|_Q$ uniformly. The two components of its
metric dual have exterior derivatives of size $O(1)$ and $O(t^{-1})$
in the fixed metrics $g$ and $Q$. A unit horizontal lift has component
norms at most $1$ and $\sqrt t$, respectively. Thus the exterior
derivative on two such lifts is $O(1)$. Its value there is
$-2\langle A(\cdot,\cdot),Z_\xi\rangle$, giving the required bound.

O'Neill's formula gives, uniformly on \(U\),
\begin{align*}
 K_{g_t}(V_i,V_j)
 &=\kappa t\frac{t\lambda_i}{1+t\lambda_i}
                  \frac{t\lambda_j}{1+t\lambda_j}+O(1)
   =\kappa t+O(1) \qquad (i\ne j),\\
 K_{g_t}(X_a,V_i)&=O(1),\qquad K_{g_t}(X_a,X_b)=O(1) \qquad (a\ne b).
\end{align*}
The only unbounded contribution is the group sectional curvature on
pairs of orbit lifts. Hence \(\scal_{g_t}=6\kappa t+O(1)\) and
\(\Ric_{g_t}(X_a,X_a)=O(1)\). There are at least two perpendicular
directions to the orbits. For an orthonormal pair in those directions,
the Weyl tensor therefore satisfies
\[
 W_{g_t}(X_1,X_2,X_1,X_2)
   =\frac{6\kappa t}{(d-1)(d-2)}+O(1).
\]
By \eqref{eq:cheeger},
\(dV_{g_t}=\prod_{i=1}^3(1+t\lambda_i)^{-1/2}dV_g\) on \(U\).
It follows that for some \(c>0\) and all large \(t\),
\begin{equation}\label{eq:conformal-weyl-energy}
 \int_M |W_{g_t}|^{d/2}_{g_t}\,dV_{g_t}
       \ge c\,t^{(d-3)/2}.
\end{equation}
The integral is continuous and invariant under diffeomorphisms and
conformal changes, since \(|W_{e^{2u}g}|_{e^{2u}g}=e^{-2u}|W_g|_g\).
By Bettiol and Mendes~\cite[Theorem~2.7]{BM}, each ray \(g_t\)
consists of strongly positively curved metrics, so its classes stay in their original
components in all three moduli spaces. The unbounded continuous
integral in \eqref{eq:conformal-weyl-energy} proves noncompactness.
\end{proof}

\begin{proof}[Proof of Theorem~\ref{thm:geometry-main}]
For the two residual actions the positive-dimensional orbits have full
measure. Their fixed sets are $S^1$ and $S^3$, respectively, and both
actions are nontransitive. Proposition~\ref{prop:noncompact}
applies to every constructed metric. Distinctness in the curvature
moduli spaces follows from the different $|s|$-values, and
Proposition~\ref{prop:conformal-branches} gives the assertion about
conformal classes.
\end{proof}

\section{Divisibility and smooth periods}\label{sec:period-arithmetic}
\subsection{A divisibility condition for the slice degree}

\begin{theorem}\label{thm:slice-divisibility}
Every slice degree in the one-sided family is divisible by
\begin{equation}\label{eq:slice-divisor}
 D_b=2^{2\lceil(b-1)/2\rceil}
       \prod_{p\,\text{odd prime}}p^{\lfloor 2(b-1)/(p-1)\rfloor}.
\end{equation}
For $b=2,3,4$ the image of the slice-degree map is exactly
$D_b\Z$, with $D_b=12,180,15120$, respectively.
\end{theorem}

\begin{proof}
The calculation extends the twisted index argument of
Chen, Deng and Zhang~\cite[Remark~2.2]{CDHZ}. Write $k=k(\beta)$ and restrict the
quaternionic line bundle $\xi_\beta$ to
$X_j=S^4\times\HP^j$ for $1\le j\le b-1$. Put
$u=-c_2(\gamma)$ and $f(u)=2\cosh\sqrt u-2$. Since
$c_2(\xi_\beta)=-u-ky$ and $y^2=0$, its complex Chern character is
\[
 \operatorname{ch}(\xi_\beta)=2+f(u)+kyf'(u).
\]
The spin manifold $X_j$ has $p(TS^4)=1$ and
$p(T\HP^j)=(1+u)^{2j+2}/(1+4u)$ (see Galaz--Garc\'ia~\cite[Lemma~3.14]{GG}). For the $\widehat A$ power series
$Q(z)=(\sqrt z/2)/\sinh(\sqrt z/2)$ we have
$Q(u)^2=u/f(u)$ and $1/Q(4u)=f'(u)$. The twisted complex Dirac
index is therefore
\[
 \ind D_{X_j}^{\xi_\beta}
  = k[u^j]\left(\frac{u}{f(u)}\right)^{j+1}f'(u)^2.
\]
Here $\langle u^j y,[X_j]\rangle=1$ with the orientation of
Galaz--Garc\'ia~\cite[Lemma~3.11]{GG}. With $z=f(u)$, change variables in the formal
residue to obtain
\[
 [u^j]\left(\frac{u}{f(u)}\right)^{j+1}f'(u)^2
 =\operatorname*{Res}_{u=0}\frac{f'(u)^2}{f(u)^{j+1}}\,du
 =[z^j]F(z),\qquad
 F(z)=f'(f^{-1}(z))
     =\frac{\sqrt z\sqrt{1+z/4}}{2\operatorname{arsinh}(\sqrt z/2)}.
\]
If $j$ is odd, the real dimension $4j+4$ is divisible by eight.
The half-spin representations are then real, so the quaternionic
structure of the twist makes the complex index even (see Lawson and Michelsohn~\cite{LM}).
Thus
\begin{equation}\label{eq:twisted-degree-index}
 k[z^j]F(z)\in
 \begin{cases}
  2\Z,&j\ \text{odd},\\
  \Z,&j\ \text{even}.
 \end{cases}
\end{equation}

Set $F_j=[z^j]F(z)$. By Galaz--Garc\'ia~\cite[Proposition~5.3]{GG},
$v_2(F_j)=-j$. Equation~\eqref{eq:twisted-degree-index} gives the
power of two in \eqref{eq:slice-divisor}. For an odd prime $p$ put
$\ell=(p-1)/2$ and write
\[
 F(z)=\frac{\sqrt{1+z/4}}{A(z)},\qquad
 \eta_j=[z^j]A(z)=\frac{(-1)^j\binom{2j}{j}}{16^j(2j+1)}.
\]
If $v_p(2j+1)=s>0$, then
$j\ge(p^s-1)/2\ge s\ell$. The latter inequality is strict for
$s>1$. It follows that $v_p(\eta_j)\ge-j/\ell$, with equality for
$j>0$ only at $j=\ell$, where $v_p(\eta_\ell)=-1$.
The numerator of $F$ has $p$-integral coefficients. In the
expansion of $F=\sqrt{1+z/4}\sum_{a\ge0}(1-A)^a$, the coefficient
of $z^{t\ell}$ has a unique term of valuation $-t$, namely
$(-\eta_\ell)^t$. All other terms have larger valuation. Hence
\[
 v_p(F_j)\ge-\lfloor j/\ell\rfloor,
 \qquad v_p(F_{t\ell})=-t.
\]
Taking all $j\le b-1$ in \eqref{eq:twisted-degree-index} proves
$D_b\mid k$. In the first three cases, the degree $k_0(b)$ realized by
Galaz--Garc\'ia~\cite[Proposition~4.3 and Remark~4.6]{GG} equals $D_b$, so all
multiples of $D_b$ occur.
\end{proof}

Let $d_b$ be the positive generator of the slice-degree image.
In dimensions $23$ and $27$, equations \eqref{eq:slice-divisor}
and \eqref{comp:k0} give $d_b\in\{D_b,2D_b\}$:
\[
\begin{array}{c|r|r}
 b & D_b & k_0(b) \\ \hline
 5 & 226800 & 453600 \\
 6 & 29937600 & 59875200
\end{array}
\]

\subsection{Orders of the cyclic families}

For a transition $\beta_0$ of slice degree $k_0(b)$, put $x_b=[\Sigma_{\beta_0}]$.
The order $q_b$ of $\mu(x_b)$ in $\Q/\Z$ is the reduced denominator of $k_0(b)r_b$. The
Kervaire--Milnor homomorphism has kernel $bP_{4m}$, the subgroup
of spheres bounding parallelizable manifolds:
\[
 p_{4m-1}\colon\Theta_{4m-1}\longrightarrow\operatorname{coker}J_{4m-1},
 \qquad m=b+1.
\]
Here $J$ is the stable $J$-homomorphism. The boundary $\varepsilon_m$ of the
signature-eight parallelizable plumbing generates $bP_{4m}$.
Its invariant and the order of the group are
\begin{equation}\label{eq:parallelizable-bp}
 \mu(\varepsilon_m)=-\frac{1}{a_m 2^{2m-2}(2^{2m-1}-1)},\qquad
 |bP_{4m}|=2^{2m-2}(2^{2m-1}-1)
                 \operatorname{num}\left(\frac{4|B_{2m}|}{m}\right).
\end{equation}
The first formula is \eqref{eq:mu} and the second is the
order formula of Kervaire and Milnor~\cite{KM}. The notation
$\operatorname{num}$ means numerator in lowest terms.

\begin{proposition}\label{prop:orders-cyclic}
For $b=3,4,6$, the order of $x_b$ is $q_b$, respectively
$1016$, $32704$ and $1048448$. If $d_6=D_6$, every $\beta$ of slice
degree $d_6$ in dimension $27$ gives a class $[\Sigma_\beta]$ of order $2096896$.
\end{proposition}

\begin{proof}
Formula \eqref{eq:parallelizable-bp} makes $\mu$ injective on
$bP_{16}$, $bP_{20}$ and $bP_{28}$. The groups
$\operatorname{coker}J_{15}$ and $\operatorname{coker}J_{19}$ have
order two, and $\operatorname{coker}J_{27}=0$ by
Ravenel~\cite[Theorem~1.1.14 and Tables~A3.3--A3.4]{Ravenel}. The values $q_b$ in these
dimensions are even by Galaz--Garc\'ia~\cite[Table~3]{GG}, so
\[
 q_bx_b\in bP_{4m},\qquad \mu(q_bx_b)=0.
\]
Injectivity gives $q_bx_b=0$. The order of $\mu(x_b)$ divides
the order of $x_b$, which gives equality. Since
$\operatorname{coker}J_{27}=0$, the same argument applies to
every class in dimension $27$. Halving $k_0(6)$ doubles the
reduced denominator of $k_0(6)r_6=19949997/1048448$.
\end{proof}

\subsection{A signature congruence}

The signature detects some prime factors in the order of a sphere
that are absent from its Eells--Kuiper invariant. Define
\begin{equation}\label{eq:signature-power-series}
 F_L(b)=[z^{b+1}]\frac{1}{(1+z)\displaystyle\sum_{j\ge0}z^j/(2j+1)}.
\end{equation}
This is the $L$-genus coefficient computed by Galaz--Garc\'ia~\cite[Proposition~3.23]{GG}.

Let $p>2m+1$ be prime and set $\ell_m=[p_m]L_{4m}$. When
$a=v_p(\ell_m)>0$, put $L_{4m}^{<m}=L_{4m}-\ell_m p_m$. The signature
theorem gives an additive invariant of oriented homotopy spheres
that bound, with values in $\Z_{(p)}/p^a\Z_{(p)}$:
\begin{equation}\label{eq:signature-invariant}
 \rho_p(\Sigma)=
 \langle L_{4m}^{<m}(\bar p),[W,\Sigma]\rangle-\sign W\pmod{p^a},
 \qquad \partial W=\Sigma.
\end{equation}
The coefficients of $L_{4m}$ are $p$-integral for $p>2m+1$, by its
characteristic power series and the Bernoulli denominator formula.
For two choices of $W$, the difference in the right side of
\eqref{eq:signature-invariant} is the evaluation of $-\ell_m p_m$
on the closed manifold obtained by gluing the two fillings with
opposite orientations. This follows from the signature theorem
and additivity of the lower relative Pontryagin numbers. The
difference vanishes modulo $p^a$. Additivity of $\rho_p$ follows
by taking boundary connected sums. On $bP_{4m}$, the formula
reads $\rho_p(\partial W)=-\sign W$ for parallelizable $W$.

\begin{proposition}\label{prop:irregular-signature}
For a one-sided transition $\beta$ of slice degree $k$, put $x=[\Sigma_\beta]$.
With $p$ and $a$ as in \eqref{eq:signature-invariant},
\begin{equation}\label{eq:signature-congruence}
 \rho_p(x)\equiv kF_L(b)\pmod{p^a}.
\end{equation}
If $dx\in bP_{4m}$ and $dkF_L(b)$ is a unit in $\Z_{(p)}$, then
$p^{v_p(|bP_{4m}|)}$ divides the order of $x$.
\end{proposition}

\begin{proof}
Write $Z=Z_\beta$ and $\widehat Z=Z/\partial Z$. The classes
$X,Y\in H^4(\widehat Z;\Z)$ restrict to $c_2(\gamma),y$ on
$S^4\times\HP^{b-1}$, respectively. Their integrality follows
because $Z$ is obtained from the normal disk bundle of this
submanifold by an index-$4b$ handle (see Galaz--Garc\'ia~\cite[Proposition~3.10(i)]{GG}),
and $\partial Z$ is a homotopy sphere. The
degree-$4i$ component $P_i$ of
\[
 (1-X)^{2b}(1-X+kY)^2(1-4X)^{-1}
\]
equals the relative Pontryagin class of $Z$ for $i<m$ by
Galaz--Garc\'ia~\cite[Proposition~3.15]{GG}. Regard $P_m$ as the formal integral
class given by the same product. By
Galaz--Garc\'ia~\cite[Propositions~3.20 and~3.23]{GG},
\begin{equation}\label{eq:formal-L-evaluation}
 \langle L_{4m}(P_1,\ldots,P_m),[\widehat Z]\rangle=kF_L(b).
\end{equation}
Since $P_m$ is integral, $\ell_m P_m$ contributes zero modulo
$p^a$. Together with $\sign Z=0$, this proves
\eqref{eq:signature-congruence}. Now take a parallelizable
filling $W$ of $dx$. The coordinate of $dx$ in $bP_{4m}$ is
$\sign W/8$ modulo $|bP_{4m}|$ by Kervaire and Milnor~\cite{KM}. This coordinate is a
$p$-adic unit if $\rho_p(dx)=dkF_L(b)$ is a unit. The order of
$dx$ is then divisible by the full $p$-part of $|bP_{4m}|$.
\end{proof}

\begin{corollary}\label{cor:order23}
Let $\beta$ be a one-sided transition of slice degree $453600$ in dimension $23$.
The class $[\Sigma_\beta]$ has order $45\,263\,264$ or $135\,789\,792$.
Its powers give
at least $45\,263\,264$ distinct oriented diffeomorphism types,
each with infinitely many strongly positively curved representatives in
distinct positive-scalar-curvature moduli components. If $d_5=D_5$,
the powers of a class of slice degree $226800$ give twice this lower bound
for the number of oriented smooth types in the one-sided family.
\end{corollary}

\begin{proof}
Here $b=5$, $m=6$, and $q=q_5=65504$ by Galaz--Garc\'ia~\cite[Table~3]{GG}.
The exponent of $\operatorname{coker}J_{23}$ is $24$ by
Ravenel~\cite[Theorem~1.1.14 and Tables~A3.3--A3.4]{Ravenel}. Since $8\mid q$, the class
$3qx_5$ lies in $bP_{24}$ and its $\mu$-invariant is zero. With
$B_{12}=-691/2730$, equation \eqref{eq:parallelizable-bp} gives
\[
 |bP_{24}|=691\cdot2096128,
 \qquad \operatorname{ord}(\mu(\varepsilon_6))=2096128,
 \qquad \ker(\mu|_{bP_{24}})\cong\Z/691.
\]
The coefficient $\ell_6$ is divisible by $691$ in $\Z_{(691)}$
by the formula
\[
 \ell_m=\frac{2^{2m}(2^{2m-1}-1)|B_{2m}|}{(2m)!}.
\]
From \eqref{eq:signature-power-series},
\[
 F_L(5)=\frac{808242712}{638512875}\equiv324\pmod{691},
 \qquad 3q\cdot453600\cdot324\equiv37\pmod{691}.
\]
The coefficients in \eqref{eq:signature-power-series} satisfy
$u_0=1$, $u_j=-\sum_{i=1}^j\bigl((2i-1)^{-1}+(2i+1)^{-1}\bigr)u_{j-i}$,
with $F_L(b)=u_{b+1}$. Proposition~\ref{prop:irregular-signature} shows
that $3qx_5$ is nonzero in $\ker(\mu|_{bP_{24}})$ and hence has
order $691$. Since $q$ divides the order of $x_5$, the order of
$x_5$ is $691q$ or $3\cdot691q$. Apply
Theorem~\ref{comp:fixed} to each power. If $k=d_5=k_0(5)/2$
is realizable, the reduced denominator of $kr_5$ is $2q$ and the
product $(3\cdot2q)kF_L(5)$ is unchanged. The same proof gives
order $691\cdot2q$ or $3\cdot691\cdot2q$ for degree $k$.
\end{proof}

Corollary~\ref{cor:order23} concerns the order of $[\Sigma_\beta]$ in $\Theta_{23}$.
The step in Theorem~\ref{thm:marked-spectrum} uses the order of
$L(\beta_*)+T_b$ in $L(A_b)/T_b$, where $k(\beta_*)=d_b$ and $T_b=L(\ker k)$.

\subsection{Further prime factors}

Let $p>2m+1$ divide the numerator of $B_{2m}$ and suppose
$p\nmid(2^{2m-1}-1)$. The coefficients giving $r_b$ in
\eqref{coeff:C} are then $p$-integral, so $p\nmid q_b$.
By Galaz--Garc\'ia~\cite[Corollary~4.5]{GG}, every prime factor of $k_0(b)$ is at most $2b-1$. If $F_L(b)\not\equiv0\pmod p$, then $\rho_p(x_b)\ne0$ by
\eqref{eq:signature-congruence}. Additivity gives $p\mid\operatorname{ord}(x_b)$.
Thus $q_b$ times the product of all such primes divides $\operatorname{ord}(x_b)$.

The recurrence in the proof of Corollary~\ref{cor:order23} gives the
following residues for primes satisfying these conditions.
\[
\begin{array}{r|r|r}
 4m-1 & p & F_L(m-1)\bmod p \\ \hline
 31 & 3617    & 1444 \\
 35 & 43867   & 22172 \\
 39 & 283     & 123 \\
 39 & 617     & 504 \\
 43 & 131     & 67 \\
 43 & 593     & 129 \\
 47 & 103     & 44 \\
 47 & 2294797 & 1653594 \\
 51 & 657931  & 58595
\end{array}
\]
For example, in dimension $47$ the powers of $x_{11}$ contain at
least $103\cdot2294797\cdot q_{11}$ oriented diffeomorphism types.
Each of these types has the infinite-component conclusion of
Theorem~\ref{comp:fixed}.

\section*{Funding}
\begingroup
\emergencystretch=4em
Kefeng Liu is partially supported by the National Key Research and
Development Program of China (grant~2024YFA1013201), the Natural Science
Foundation of Chongqing (grant~CSTB2024NSCQ-LZX0040), and the Special
Project of Chongqing Municipal Science and Technology Bureau
(grant~2025CCZ015).

Liangdi Zhang is supported by the National Natural Science Foundation
of China (grant~12601080), the General Program of the Natural Science
Foundation of Chongqing (grant~CSTB2026NSCQ-GPX1340), the Scientific
Research Foundation of Chongqing University of Technology
(grant~2026ZDZ012), the Youth Project of the Science and Technology
Research Program of Chongqing Education Commission of China
(grant~KJQN202601108) and the Chongqing Natural Science Foundation
Innovation and Development Joint Fund (grant~CSTB2025NSCQ-LZX0059).
\par\endgroup

\section*{Declaration of AI use}
ChatGPT was used for preliminary proof development, numerical
experiments, and proofreading. Anthropic's Claude Opus was used for
language editing. The authors take full responsibility for the
content of this article.

\end{document}